\documentclass[12pt]{amsart}
\usepackage[english]{babel}
\usepackage[T1]{fontenc}
\usepackage[latin1]{inputenc}
\usepackage{a4} 
\usepackage[all]{xy}
\usepackage{verbatim}
\usepackage{amsfonts}
\usepackage{amsmath,amssymb,amsthm}
\usepackage{enumerate}
\usepackage{xspace}
\usepackage{euscript}
\usepackage{pxfonts}
\usepackage{mathrsfs}  
\usepackage{indentfirst}
\usepackage[colorlinks,linkcolor=red,citecolor=blue,urlcolor=black]{hyperref}

\newtheorem{theorem}{Theorem}[section]
\newtheorem{lemma}[theorem]{Lemma}
\newtheorem{proposition}[theorem]{Proposition}
\newtheorem{corollary}[theorem]{Corollary}
\theoremstyle{remark}
\newtheorem{remark}[theorem]{Remark}
\newtheorem{example}[theorem]{Example}
\newcommand{\C}{\mathbb C}

\newcommand{\B}{\mathcal B(H)}
\newcommand{\F}{\mathcal F(H)}

\newcommand{\id}{\operatorname{id}}

\title[Surjective linear preservers of algebraic operators]{Surjective linear maps preserving algebraic operators}
\author{Abdellatif Bourhim }
\address{ Syracuse University, Department of Mathematics, 215 Carnegie Building, Syracuse, NY 13244, USA}
 \email{abourhim@syr.edu}
        
\author{Mostafa Mbekhta  }
\address{  Universit\'e de  Lille, 
          D\'epartement de Math\'ematiques,
        UMR-CNRS 8524, Labo. P. Painlev\'e \;  \quad
           59655 Villeneuve d'Ascq Cedex
        France.}

\email{mostafa.mbekhta@univ-lille.fr}

\author{Mourad Oudghiri }
\address{D\'epartement de Math\'ematiques, Labo LMA, Facult\'e des Sciences d'Oujda, 60000 Oujda, Maroc}

\email{m.oudghiri@ump.ac.ma}

\keywords{Linear preservers, algebraic operators, perturbation classes,
finite-rank operators, Calkin algebra\\
This work was partially supported in part by CDP C2EMPI and institutional
partners for the R-CDP-24-004-C2EMPI project and by Fincome program 470/2022 from CNRST- Morocco.}

\date{}

\begin{document}
\begin{abstract}
Let $\mathcal B(H)$ be the algebra of all bounded linear operators on an infinite-dimensional complex Hilbert space $H$.
We characterize surjective linear maps on $\mathcal B(H)$
preserving algebraic operators in both directions, without
assuming continuity or unitality. We show that, modulo finite-rank
operators and scalars, each such map agrees with a nonzero scalar
multiple of an automorphism or antiautomorphism of
$\mathcal B(H)/\mathcal F(H)$. We also characterize surjective
linear maps preserving algebraic elements in both directions on
this quotient and on the Calkin algebra.
\end{abstract}

\maketitle

\section{Introduction and main results}

Let $H$ be an infinite-dimensional complex Hilbert space, and let
$\mathcal{B}(H)$ denote the algebra of all bounded linear operators
on $H$. 
We denote by $\mathcal{F}(H)$ and $\mathcal{K}(H)$ the ideals of
finite-rank and compact operators in $\mathcal{B}(H)$, respectively. Let 
\[
\mathcal C_0(H):=\mathcal B(H)/\mathcal F(H)
\qquad\mbox{and}\qquad
\mathcal C(H):=\mathcal B(H)/\mathcal K(H),
\]
and denote by
\[
\pi_F:\mathcal B(H)\longrightarrow\mathcal C_0(H)
\qquad\mbox{and}\qquad
\pi_K:\mathcal B(H)\longrightarrow\mathcal C(H)
\]
the corresponding canonical quotient maps. Here, $\mathcal C(H)$
is the Calkin algebra, whereas $\mathcal C_0(H)$ is regarded as
a purely algebraic quotient since $\mathcal F(H)$ is not closed.
An element $a$ of a unital complex algebra $A$ is said
to be algebraic if $p(a)=0$ for some nonzero complex polynomial $p$.
We denote by $\mathcal{A}(A)$ the set of all algebraic elements
of $A$.

A long-standing problem in the theory of linear preservers is
to characterize all surjective linear maps
$\Phi:\B\longrightarrow\B$ that preserve algebraic
operators in both directions. More precisely, the problem is
to determine all such maps satisfying
\begin{equation}\label{alg-def}
T\in\mathcal A(\B)
\quad\Longleftrightarrow\quad
\Phi(T)\in\mathcal A(\B)
\end{equation}
for every $T\in\B$. Note that the polynomial annihilating an algebraic operator $T\in\B$ in \eqref{alg-def} may depend on $T$, and no restriction is imposed on its degree. We also would like to point out that if $H$ is a finite-dimensional Hilbert space, every operator is algebraic by the
Cayley--Hamilton theorem. Consequently, every map on $\B$
trivially preserves algebraic operators in both directions, and
hence the problem is of interest only in the infinite-dimensional
setting. For related preserver problems, we refer the interested reader to the survey articles \cite{BourhimMashreghiSurvey,BresarSurvey,LiPierce,MbekhtaSurvey,PierceSurvey}.

Several contributions have been made towards the solution of
this problem by considering particular classes of algebraic
operators.  In 1995, Omladi\v{c} and \v{S}emrl
\cite{OmladicSemrl1995} investigated linear maps preserving
potent operators. In the same year, \v{S}emrl
\cite{Semrl1995} obtained a complete description of surjective
linear maps on $\B$ preserving nilpotent operators in both
directions. Subsequently, \v{S}emrl \cite{Semrl1996} considered a more
general class of algebraic operators by fixing a complex
polynomial $P$ of degree at least two. He characterized
surjective unital linear maps
$\Phi:\B\longrightarrow\B$ satisfying
\[
P(T)=0\quad\Longleftrightarrow\quad P(\Phi(T))=0
\]
for every $T\in\B$. Further developments of this result were
obtained by Bai and Hou \cite{BaiHou2002} and Hou and Hou
\cite{HouHou2002}, who investigated several variants of the
problem under different assumptions on the underlying maps and
operator algebras. Souilah \cite{Souilah} characterized surjective unital additive
maps preserving in both directions either invertible or
noninvertible algebraic operators.
When the polynomial is allowed to vary but its degree is bounded
by two, one obtains the class of quadratic operators. Oudghiri and
Souilah \cite{OudghiriSouilah2016Quadratic} characterized the
surjective linear maps on $\mathcal B(H)$ preserving this class
in both directions.

In the present paper, we solve this long-standing problem in
full generality by providing a complete characterization of
surjective linear maps on $\B$ that preserve algebraic
operators in both directions, without assuming injectivity, continuity or unitality.

\begin{theorem}\label{thm:bh}
Let $\Phi:\mathcal B(H)\to\mathcal B(H)$ be a linear map and set
\[
    \mathcal P:=\mathcal F(H)+\mathbb C I_H.
\]
Then the following statements are equivalent.
\begin{enumerate}[(i)]
    \item $\Phi$ is surjective and preserves algebraic operators
    in both directions.

    \item $\Phi(\mathcal P)=\mathcal P$ and there exist a nonzero
    scalar $\lambda$, an automorphism or antiautomorphism $J$ of
    $\mathcal C_0(H)$, and a linear functional $f$ on $\mathcal B(H)$
    such that
    \begin{equation}\label{eq:main}
        \pi_F(\Phi(T))
        =\lambda J(\pi_F(T))+f(T)1
        \qquad (T\in\mathcal B(H)).
    \end{equation}
\end{enumerate}
Moreover, the triple $(\lambda,J,f)$ in \eqref{eq:main} is
uniquely determined by $\Phi$.
\end{theorem}

A couple of comments must be added to the statement of this theorem. First, the two requirements in the second assertion of aforementioned theorem  play different roles.
The form \eqref{eq:main} alone guarantees preservation of algebraicity
in both directions. It also implies
\[
 \Phi^{-1}(\mathcal P)=\mathcal P
 \qquad\text{and hence}\qquad \ker\Phi\subseteq\mathcal P.
\]
In particular, the kernel inclusion is a consequence of the
representation, even when $\Phi$ fails to be surjective. The condition 
$\Phi(\mathcal P)=\mathcal P$ is precisely what ensures surjectivity
under \eqref{eq:main}. 
To see why this condition is needed, choose an algebraic complement
$M$ of $\mathcal F(H)$ in $\mathcal B(H)$ containing $I_H$ and let
$\Phi$ be the projection onto $M$ along $\mathcal F(H)$. Then
\eqref{eq:main} holds with $\lambda=1$, $J=\id$ and $f=0$, yet
$\Phi(\mathcal P)=\mathbb C I_H$ and $\Phi$ is not surjective.

Lastly, let us point out that even a bounded unital linear surjection preserving algebraic
operators in both directions need not be injective.
Indeed, let $V$ be the unilateral shift on $H=\ell^2(\mathbb N)$
and set $\Phi(T)=V^*TV$. Clearly, $\Phi$ is surjective since
$\Phi(VTV^*)=T$ for every $T\in\mathcal B(H)$, and it is not
injective since $\Phi(I_H-VV^*)=0$ and $I_H-VV^*\ne0$.
Moreover, $V\Phi(T)V^*$ is unitarily equivalent to
$\Phi(T)\oplus 0$ and differs from $T$ by a finite-rank
operator. Hence $\Phi$ preserves algebraic operators in both
directions.

The proof of Theorem~\ref{thm:bh} relies on a characterization of surjective linear maps on $\mathcal{C}_0(H)$ that preserve algebraic elements in both directions. This characterization extends to the Calkin algebra $\mathcal{C}(H)$ and constitutes the second main result of this paper, stated in the following theorem. In contrast to Theorem~\ref{thm:bh}, every such map is necessarily injective and hence bijective.

\begin{theorem}\label{thm:quotient}
Let $A=\mathcal{C}_0(H)$ or $A=\mathcal{C}(H)$,
and let $\Phi:A\to A$ be a surjective linear map.
The following statements are equivalent:

\begin{enumerate}[(i)]

\item $\Phi$ preserves algebraic elements in both
directions.

\item There exist a nonzero scalar $\lambda$,
an automorphism or antiautomorphism $J$ of $A$,
and a linear functional $h$ on $A$ with
$\lambda+h(1)\ne 0$ such that
\begin{equation}\label{eq:standard}
    \Phi(a)=\lambda J(a)+h(a)1
    \qquad(a\in A).
\end{equation}

\end{enumerate}

In this case, $\Phi$ is bijective and the representation
\eqref{eq:standard} is unique. Moreover, if $A=\mathcal{C}(H)$, then $J$ is automatically continuous
and $\Phi$ induces a continuous linear bijection of
$A/\mathbb C1$ with continuous inverse. 
\end{theorem}

Although surjective linear maps on $\mathcal{B}(H)$ preserving
algebraic operators in both directions need not be continuous,
Theorem~\ref{thm:bh} yields an automatic continuity result
at the level of the Calkin algebra modulo scalars.

\begin{corollary}\label{cor:calkin}
Let $\Phi:\mathcal{B}(H)\to\mathcal{B}(H)$ be a surjective
linear map preserving algebraic operators in both directions,
and let $\lambda$, $J$, and $f$ be as in
Theorem~\ref{thm:bh}.
Then $J$ induces a continuous automorphism or antiautomorphism
$J_0$ of $\mathcal{C}(H)$ such that
\begin{equation}\label{eq:calkin}
    \pi_K(\Phi(T))
    =\lambda J_0(\pi_K(T))+f(T)1
    \qquad (T\in\mathcal{B}(H)).
\end{equation}
In particular,
\[
    \Phi(\mathcal{K}(H)+\mathbb{C}I_H)
    =\mathcal{K}(H)+\mathbb{C}I_H,
\]
and the induced linear bijection of
$\mathcal{B}(H)/(\mathcal{K}(H)+\mathbb{C}I_H)$
is continuous.
\end{corollary}

Our approach is inspired by Bre\v{s}ar's work on
commutativity-preserving maps \cite{Bresar1993,Bresar2007}.
The main difficulty consists in showing that the preservation
of algebraicity implies a suitable commutativity condition.
Once this condition is established, Bre\v{s}ar's results on
maps between matrix rings \cite{Bresar2007} enable us to
obtain the desired characterization.

The examples in Section~\ref{sec:remarks} show that
\eqref{eq:calkin} alone does not imply preservation of algebraicity
and that $J$ in \eqref{eq:main} need not be induced by an
automorphism or antiautomorphism of $\mathcal B(H)$.

\section{Preliminary results}

We begin with some preliminary results concerning the perturbation
class of algebraic elements and the structure of the quotient
algebras involved in our main results.

Let $A$ be a unital complex algebra. Following
\cite[Definition~5.5.1]{Caradus}, we define the perturbation
class of $\mathcal{A}(A)$ by
\[
    \mathcal{P}(A)
    :=\{b\in A:\ a+b\in\mathcal{A}(A)
    \text{ for every }a\in\mathcal{A}(A)\}.
\]
Since $\mathcal{A}(A)$ is invariant under scalar multiplication,
$\mathcal{P}(A)$ is a linear subspace of $A$
(see also \cite[Lemma~5.5.3]{Caradus}). Moreover, since
algebraicity is preserved under scalar translations and
$0\in\mathcal{A}(A)$, we have
\[
    \mathbb{C}1\subseteq\mathcal{P}(A)
    \subseteq\mathcal{A}(A).
\]
Recall that an operator $T\in\mathcal{B}(H)$ is said
to be polynomially compact if $p(T)$ is compact for
some nonzero complex polynomial $p$. We denote by
$\mathcal{K}_e(H)$ the set of all polynomially compact
operators on $H$. The perturbation class of polynomially compact
operators was characterized by Souilah
\cite{Souilah2025} in the setting of separable
Hilbert spaces. The following proposition extends
his result to arbitrary infinite-dimensional
Hilbert spaces.

\begin{proposition}\label{prop:polynomially-compact}
Let $H$ be an infinite-dimensional complex Hilbert
space. Then
\[
    \{S\in\mathcal{B}(H):
    \mathcal{K}_e(H)+S\subseteq\mathcal{K}_e(H)\}
    =\mathcal{K}(H)+\mathbb{C}I_H.
\]
\end{proposition}

\begin{proof}
Since polynomial compactness is invariant under
scalar and compact perturbations, the inclusion
from right to left is immediate.
Conversely, let $S\in\mathcal{B}(H)$ be such that
\[
    \mathcal{K}_e(H)+S\subseteq\mathcal{K}_e(H).
\]
We first observe that every separable subspace of $H$
is contained in a separable closed subspace reducing
$S$. Indeed, if $M_0$ is a separable subspace of $H$,
define inductively
\[
    M_{n+1}=\overline{M_n+S(M_n)+S^*(M_n)}
    \qquad(n\geq0).
\]
Then
\[
    M=\overline{\bigcup_{n\geq0}M_n}
\]
is a separable closed subspace containing $M_0$
and invariant under both $S$ and $S^*$.
Consequently, $M$ reduces $S$.

Let $M$ be an arbitrary separable infinite-dimensional
closed subspace of $H$ reducing $S$, and set
$S_M=S|_M$.
We claim that
\[
    \mathcal{K}_e(M)+S_M\subseteq\mathcal{K}_e(M).
\]
Indeed, let $T\in\mathcal{K}_e(M)$ and consider
the operator $\widetilde{T}=T\oplus0$ with respect
to the decomposition $H=M\oplus M^\perp$.
If $p$ is a nonzero polynomial such that $p(T)$
is compact, then
\[
    \widetilde{T}p(\widetilde{T})=Tp(T)\oplus0
\]
is compact. Thus, $\widetilde{T}\in\mathcal{K}_e(H)$
and hence $\widetilde{T}+S\in\mathcal{K}_e(H)$.
Since $M$ reduces $\widetilde{T}+S$, it follows
that $T+S_M\in\mathcal{K}_e(M)$, as claimed.
By \cite[Theorem~2.1]{Souilah2025}, there exists
a scalar $\lambda_M$ such that
\[
    S_M-\lambda_M I_M\in\mathcal{K}(M).
\]

Fix a separable infinite-dimensional closed subspace
$M_0$ reducing $S$ and set $\lambda=\lambda_{M_0}$.
For every separable closed subspace $M$ reducing $S$
and containing $M_0$, we have
\[
    (\lambda_M-\lambda)I_{M_0}\in\mathcal{K}(M_0).
\]
Since $M_0$ is infinite-dimensional, we obtain
$\lambda_M=\lambda$.

Suppose that $S-\lambda I_H$ is not compact.
Then there exists a bounded sequence $(x_n)_{n\geq1}$
in $H$ such that the sequence
$((S-\lambda I_H)x_n)_{n\geq1}$ has no convergent
subsequence.
By the observation at the beginning of the proof, there exists
a separable closed subspace $M$ reducing $S$ and containing
both $M_0$ and all the vectors $x_n$.
However,
\[
    (S-\lambda I_H)|_M
    =S_M-\lambda_M I_M\in\mathcal{K}(M),
\]
a contradiction. Therefore,
$S-\lambda I_H\in\mathcal{K}(H)$.
\end{proof}

The following lemma shows that a surjective linear map preserving algebraicity in both directions leaves the perturbation class invariant under both images and preimages. The latter property ensures the injectivity of the induced map on the quotient.

\begin{lemma}\label{lem:preimage}
Let $A$ be a unital complex algebra and let $\Phi:A\to A$ be
a surjective linear map preserving algebraic elements in both
directions. Then
\[
    \Phi^{-1}(\mathcal P(A))=\mathcal P(A)
    \quad\text{and}\quad
    \Phi(\mathcal P(A))=\mathcal P(A).
\]
In particular, the following assertions hold.
\begin{enumerate}[\rm (i)]
    \item $\ker\Phi\subseteq\mathcal P(A)$ and $\Phi$
    induces a linear bijection on $A/\mathcal P(A)$.

    \item If $\mathcal P(A)=\mathbb C1$, then $\Phi$ is
    bijective.
\end{enumerate}
\end{lemma}

\begin{proof}
Surjectivity and preservation in both directions give
$\Phi(\mathcal A(A))=\mathcal A(A)$. Hence for every $b\in A$,
\[
\begin{aligned}
 b\in\mathcal P(A)
 &\iff a+b\in\mathcal A(A)\quad\text{for all }a\in\mathcal A(A)\\
 &\iff \Phi(a)+\Phi(b)\in\mathcal A(A)
             \quad\text{for all }a\in\mathcal A(A)\\
 &\iff \Phi(b)\in\mathcal P(A).
\end{aligned}
\]
This proves the inverse image equality, and surjectivity gives
the image equality. In particular, $\ker\Phi\subseteq\mathcal P(A)$.
The induced map on $A/\mathcal P(A)$ is injective by the inverse
image equality and surjective by the surjectivity of $\Phi$. Finally, if $\mathcal P(A)=\mathbb C1$, the
restriction of $\Phi$ to $\mathbb C1$ is a surjective linear
endomorphism of a one-dimensional space. It is therefore
injective, and the kernel inclusion gives $\ker\Phi=\{0\}$.
\end{proof}

We now distinguish the perturbations on $\B$ from those on its two quotients. The first assertion explains why the finite-rank quotient detects algebraicity exactly.

\begin{remark}\label{rem:finite}
The following observations will be useful in the sequel.

\begin{enumerate}[(i)]

\item For every $T\in\mathcal{B}(H)$, we have
\[
    T\in\mathcal{A}(\mathcal{B}(H))
    \quad\Longleftrightarrow\quad
    \pi_F(T)\in\mathcal{A}(\mathcal{C}_0(H)).
\]
Indeed, this follows from the fact that every finite-rank
operator is algebraic. In particular,
\[
    \mathcal{F}(H)+\mathcal{A}(\mathcal{B}(H))
    =\mathcal{A}(\mathcal{B}(H)).
\]

\item By \cite[Theorem~2.1]{OudghiriSouilah},
\[
    \mathcal{P}(\mathcal{B}(H))
    =\mathcal{F}(H)+\mathbb{C}I_H.
\]

\item $\mathcal{P}(\mathcal{C}_0(H))=\mathbb{C}1$.
Indeed, by (i) and (ii), we have
\[
    \pi_F^{-1}(\mathcal{P}(\mathcal{C}_0(H)))
    =\mathcal{P}(\mathcal{B}(H))
    =\mathcal{F}(H)+\mathbb{C}I_H,
\]
which yields the desired equality.

\item $\mathcal{P}(\mathcal{C}(H))=\mathbb{C}1$.
Indeed, since
\[
    \mathcal{K}_e(H)
    =\pi_K^{-1}(\mathcal{A}(\mathcal{C}(H))),
\]
it follows from Proposition~\ref{prop:polynomially-compact}
that
\[
\begin{aligned}
    \pi_K^{-1}(\mathcal{P}(\mathcal{C}(H)))
    &=\{S\in\mathcal{B}(H):
    \mathcal{K}_e(H)+S\subseteq\mathcal{K}_e(H)\}\\
    &=\mathcal{K}(H)+\mathbb{C}I_H.
\end{aligned}
\]
This yields the desired equality.
\end{enumerate}
\end{remark}

Recall that every operator in $\mathcal{B}(H)$ is the sum
of five idempotents and also the sum of five square-zero
operators (see \cite[Theorems~1 and~2]{PearcyTopping}).
Consequently, the same holds for the quotient algebras
$\mathcal{C}_0(H)$ and $\mathcal{C}(H)$.

\begin{proposition}\label{prop:corners}
Let $A=\mathcal C_0(H)$ or $A=\mathcal C(H)$, and let
$p\in A$ be a nonzero idempotent. Then there exists a closed
infinite-dimensional subspace $M$ of $H$ such that, as
complex algebras,
\[
    pAp\simeq
    \begin{cases}
        \mathcal C_0(M) & \text{if } A=\mathcal C_0(H),\\
        \mathcal C(M)   & \text{if } A=\mathcal C(H).
    \end{cases}
\]
Consequently,
\[
    \mathcal P(pAp)=\mathbb Cp,
\]
and $pAp$ is linearly spanned by its idempotents and by
its square-zero elements.
\end{proposition}

\begin{proof}
Suppose first that $A=\mathcal{C}_0(H)$.
Choose $T\in\mathcal{B}(H)$ such that $\pi_F(T)=p$.
Since $T^2-T$ is of finite rank, the subspace
$M=\ker(T^2-T)$ is closed, $T$-invariant and of finite
codimension in $H$. With respect to the decomposition
$H=M\oplus M^\perp$, we have
\[
    T=\begin{pmatrix}
        B & C\\
        0 & D
    \end{pmatrix},
\]
where $B^2=B$. Thus, $T$ differs by a finite-rank operator
from the idempotent
\[
    P=\begin{pmatrix}
        B & 0\\
        0 & 0
    \end{pmatrix}.
\]
In particular, $\pi_F(P)=p$. Since $p\ne0$, the closed
subspace $PH$ is infinite-dimensional. Moreover, we have the following algebra isomorphisms
\[
    pAp\simeq
    P\mathcal{B}(H)P/P\mathcal{F}(H)P
    \simeq\mathcal{C}_0(PH).
\]

Suppose now that $A=\mathcal{C}(H)$. Since every idempotent in a unital $C^*$-algebra is similar
to a projection (see \cite[Proposition~4.6.2]{Blackadar}), we may
assume that $p$ is a projection. Choose a self-adjoint lift
$T\in\mathcal{B}(H)$ of $p$ and set
$P=\mathbf{1}_{[1/2,\infty)}(T)$. By the bounded Borel functional calculus,
\[
    T-P=g(T)(T^2-T),
\]
where $g(t)=1/(t-1)$ for $t<1/2$ and $g(t)=1/t$ for
$t\geq 1/2$. Since $g$ is bounded and $T^2-T$ is compact,
we have $\pi_K(P)=p$. Thus $PH$ is infinite-dimensional,
and we obtain
\[
    pAp\simeq
    P\mathcal{B}(H)P/P\mathcal{K}(H)P
    \simeq\mathcal{C}(PH).
\]

In either case, the desired assertions follow from
Remark~\ref{rem:finite} and the aforementioned result
of Pearcy and Topping.
\end{proof}

The following lemma will be useful in establishing
the connection between algebraicity and commutativity.

\begin{lemma}\label{lem:polynomial}
Let $A$ be a unital complex algebra and let
\[
    a(z)=\sum_{j=0}^{k}z^j a_j,
\]
where $k\geq1$ and $a_0,\ldots,a_k\in A$.
Suppose that $a(z)$ is algebraic for an uncountable set
of complex numbers $z$. Then the following assertions hold.
\begin{enumerate}[\rm (i)]
    \item $a(z)$ is algebraic for every $z\in\mathbb C$,
    and the degrees of its minimal polynomials are
    uniformly bounded.

    \item If $a_0=p$ is a nontrivial idempotent and
    $q=1-p$, then $pa_1p$ and $qa_1q$ are algebraic
    in $pAp$ and $qAq$, respectively.
\end{enumerate}
\end{lemma}

\begin{proof}
(i) For each positive integer $n$, let
\[
    E_n=\{z\in\mathbb{C}:\,
    1,a(z),\ldots,a(z)^n
    \text{ are linearly dependent}\}.
\]
Clearly, $z\in E_n$ if and only if $a(z)$ is algebraic
and its minimal polynomial has degree at most $n$.

We first show that each $E_n$ is either finite or equal
to $\mathbb C$. Fix a positive integer $n$. Since each of
$1,a(z),\ldots,a(z)^n$ is a polynomial in $z$ with
coefficients in $A$, the subspace $V_n$ of $A$ spanned by
all their coefficients is finite-dimensional. In particular,
\[
    1,a(z),\ldots,a(z)^n\in V_n
    \qquad (z\in\mathbb C).
\]
Choose a basis of $V_n$ and let $M(z)$ be the matrix whose
columns are the coordinates of these $n+1$ elements with
respect to this basis. The entries of $M(z)$ are scalar
polynomials in $z$, and
\[
    z\in E_n\quad\Longleftrightarrow\quad
    \operatorname{rank}M(z)<n+1.
\]

Suppose that $E_n\ne\mathbb C$ and choose
$z_0\in\mathbb C\setminus E_n$. Since $M(z_0)$ has rank
$n+1$, some minor of order $n+1$ of $M(z)$ is a polynomial
which does not vanish at $z_0$. On the other hand, this
polynomial vanishes at every point of $E_n$. Hence $E_n$
is finite.

By hypothesis, the set
\[
    \bigcup_{n\geq1}E_n
    =\{z\in\mathbb C:\,a(z)\text{ is algebraic}\}
\]
is uncountable. Since a countable union of finite sets
is at most countable, $E_n$ must be infinite for some
positive integer $n$. Consequently, $E_n=\mathbb C$,
which proves (i).

(ii) Since $a_0=p$ is an idempotent, the expression
\[
    b(z)=\frac{a(z)^2-a(z)}{z}
    \qquad(z\ne0)
\]
extends to a polynomial in $z$ with coefficients in $A$,
and
\[
    b(0)=pa_1+a_1p-a_1=pa_1p-qa_1q.
\]
For every nonzero $z\in\mathbb C$, $b(z)$ is algebraic
as a polynomial in the algebraic element $a(z)$.
Applying (i) to $b(z)$, we conclude that $b(0)$ is
algebraic.

Let $P$ be a nonzero polynomial annihilating $b(0)$.
Since $pq=qp=0$, multiplying the equality $P(b(0))=0$
on both sides by $p$ and then by $q$ shows that
$P$ annihilates $pa_1p$ in $pAp$ and $P(-z)$ annihilates
$qa_1q$ in $qAq$. This completes the proof.
\end{proof}

We conclude this section by recording two structural
properties of quotient algebras of $\mathcal B(H)$.
These properties will allow us to apply a result of
Bre\v{s}ar \cite[Corollary~3.2]{Bresar2007} in the next
section.

\begin{proposition}\label{prop:structure}
Let $\mathcal I$ be a proper two-sided ideal of
$\mathcal B(H)$ and set $A=\mathcal B(H)/\mathcal I$.
Then $Z(A)=\mathbb C1$ and, for every positive integer $n$,
there exists a unital complex algebra isomorphism
$A\simeq M_n(A)$.
\end{proposition}

\begin{proof}
Since $Z(\mathcal B(H))=\mathbb C I_H$, the first assertion
follows immediately from \cite[Corollary~4]{BerSukochev}.

For the second assertion, choose isometries
$V_1,\ldots,V_n\in\mathcal B(H)$ with mutually orthogonal
ranges such that $\sum_{i=1}^n V_iV_i^*=I_H$.
The map
\[
    T\longmapsto (V_i^*TV_j)_{i,j=1}^n
\]
is a unital algebra isomorphism from $\mathcal B(H)$
onto $M_n(\mathcal B(H))$. Since $\mathcal I$ is a
two-sided ideal and
\[
    T=\sum_{i,j=1}^n V_i(V_i^*TV_j)V_j^*,
\]
this isomorphism maps $\mathcal I$ onto $M_n(\mathcal I)$.
Consequently,
\[
    \mathcal B(H)/\mathcal I
    \simeq M_n(\mathcal B(H))/M_n(\mathcal I)
    \simeq M_n(\mathcal B(H)/\mathcal I).
    \qedhere
\]
\end{proof}

\section{Algebraicity and commutativity}

Throughout this section, $A$ denotes either $\mathcal C_0(H)$
or $\mathcal C(H)$. Let $\Phi:A\to A$ be a surjective linear
map preserving algebraic elements in both directions.
By Remark~\ref{rem:finite}(iii)--(iv), we have
$\mathcal P(A)=\mathbb C1$. It follows from
Lemma~\ref{lem:preimage} that $\Phi$ is bijective and
$\Phi(1)=\alpha1$ for some nonzero scalar $\alpha$.
Replacing $\Phi$ by $\alpha^{-1}\Phi$, we may therefore
assume that $\Phi$ is unital.

Our first objective is to establish the commutation identity
\[
    [\Phi(a^2),\Phi(a)]=0 \qquad (a\in A),
\]
where $[a,b]:=ab-ba$ denotes the commutator of $a$ and $b$.
To this end, consider the alternating bilinear map
$B:A\times A\to A$ defined by
\[
    B(x,y)=\Phi^{-1}([\Phi(x),\Phi(y)])
    \qquad (x,y\in A).
\]
Since $\Phi$ is unital, we have $B(1,x)=0$ for every $x\in A$.

We first establish the following property of $B$.

\begin{lemma}\label{lem:compress-comm}
For every idempotent $p\in A$ and every $x\in A$, we have
\[
    pB(p,x)p\in\mathbb{C}p.
\]
\end{lemma}

\begin{proof}
The assertion is immediate if $p=0$ or $p=1$.
Since $A$ is linearly spanned by its square-zero elements
and $\Phi$ is bijective, it suffices to consider the case
where $\Phi(x)^2=0$.

Let $u\in\mathcal{A}(pAp)$ and set $n=\Phi(x)$.
Since $p$ is the identity of $pAp$, the element $p+tu$ is
algebraic in $pAp$ for every $t\in\mathbb C$. It is also
algebraic in $A$. Indeed, if a nonzero polynomial $P$ annihilates
it in $pAp$, then $zP(z)$ annihilates it in $A$.
As $(1-tn)^{-1}=1+tn$ and $\Phi$ preserves algebraicity in
both directions, the polynomial curve
\[
    \gamma(t)=\Phi^{-1}\bigl((1-tn)\Phi(p+tu)(1+tn)\bigr)
\]
consists of algebraic elements. Expanding $\gamma(t)$, we obtain
\[
    \gamma(t)=p+t(u+B(p,x))+t^2a_2+t^3a_3
\]
for some $a_2,a_3\in A$. By Lemma~\ref{lem:polynomial}, we have
\[
    u+pB(p,x)p = p\left(u+B(p,x)\right)p \in\mathcal{A}(pAp).
\]
Since $u$ is an arbitrary algebraic element of $pAp$,
it follows from Proposition~\ref{prop:corners} that
\[
    pB(p,x)p\in\mathcal{P}(pAp)=\mathbb{C}p.
\]
This completes the proof.
\end{proof}

Applying Lemma~\ref{lem:compress-comm} to $1-p$ and using
$B(1,x)=0$, we also obtain
\[
    (1-p)B(p,x)(1-p)\in\mathbb{C}(1-p).
\]

\begin{lemma}\label{lem:orthogonal}
If $p,q\in A$ are idempotents such that $pq=qp=0$, then
\[
    [\Phi(p),\Phi(q)]=0.
\]
\end{lemma}

\begin{proof}
The assertion is immediate if $p=0$, $q=0$, or $p+q=1$.
Assume therefore that $p$, $q$, and $r:=1-p-q$ are nonzero,
and set $c=B(p,q)$.
Since $B(q,p)=B(r,q)=-c$, it follows from
Lemma~\ref{lem:compress-comm} and the observation following
it that
\[
\begin{aligned}
    (1-p)c(1-p)&=\alpha(1-p),\\
    (1-q)c(1-q)&=\beta(1-q),\\
    (1-r)c(1-r)&=\gamma(1-r),
\end{aligned}
\]
for some scalars $\alpha,\beta,\gamma\in\mathbb{C}$.
Multiplying the first two equalities on both sides by $r$, we get $(\alpha-\beta)r=0$. Since $r\ne0$, we obtain $\alpha=\beta$. Similarly, multiplying the last
two equalities on both sides by $p$ gives $\beta=\gamma$.
Since $\alpha=\beta=\gamma$ and $p+q+r=1$, the above
equalities imply that
\[
    pcp=\alpha p,\quad qcq=\alpha q,\quad rcr=\alpha r,
\]
and that all off-diagonal terms vanish. Consequently,
\[
    c=pcp+qcq+rcr=\alpha 1.
\]
Hence
\[
    [\Phi(p),\Phi(q)]=\Phi(c)=\alpha 1.
\]
By the Wintner--Wielandt theorem \cite{Wielandt},
the identity of a unital Banach algebra cannot be a commutator.
Thus, if $A=\mathcal{C}(H)$, we necessarily have $\alpha=0$.
If $A=\mathcal{C}_0(H)$, the same conclusion follows by
applying the canonical homomorphism from $\mathcal{C}_0(H)$
onto $\mathcal{C}(H)$ to the above equality. This completes the proof.
\end{proof}

We now show how the commutativity of the images of
orthogonal idempotents leads to the desired commutation
identity.

\begin{proposition}\label{prop:commidentity}
For every $x\in A$, we have
\begin{equation}\label{eq:trace}
    [\Phi(x^2),\Phi(x)]=0.
\end{equation}
\end{proposition}

\begin{proof}
Let $p\in A$ be an idempotent and set $q=1-p$.
We first show that
\[
    B(pAp,qAq)=\{0\}.
\]
This is immediate if $p=0$ or $q=0$. Otherwise, by
Proposition~\ref{prop:corners}, both $pAp$ and $qAq$ are
linearly spanned by their idempotents. Since every idempotent
in $pAp$ is orthogonal to every idempotent in $qAq$, the
desired equality follows from Lemma~\ref{lem:orthogonal}
and the bilinearity of $B$.

Since $B(x,1)=0$ for every $x\in A$, we also have
\[
    B(x,p)=-B(x,q)=0\qquad(x\in pAp).
\]
Now, if $y\in A$ commutes with $p$, then $y=pyp+qyq$.
Consequently, by the bilinearity and skew-symmetry of $B$,
\begin{equation}\label{eq:commuting-idempotent}
    B(y,p)=0 \qquad\text{whenever }yp=py.
\end{equation}
Let $y\in A$ commute with $p$ and let $n\in A$ satisfy
$n^2=0$. Since $(1+zn)^{-1}=1-zn$ and similarity preserves
both idempotency and commutativity, it follows from
\eqref{eq:commuting-idempotent} that
\[
    B\bigl((1+zn)y(1-zn),(1+zn)p(1-zn)\bigr)=0
    \qquad(z\in\mathbb C).
\]
Comparing the coefficients of $z$, we obtain
\begin{equation}\label{eq:conjugation-bilinear}
    B([n,y],p)+B(y,[n,p])=0.
\end{equation}
Since this identity is linear in $n$ and $A$ is linearly
spanned by its square-zero elements, it holds for every
$n\in A$.

Now, let $x\in A$ and write $x=d+u$, where
\[
    d=pxp+qxq,\qquad u=pxq+qxp.
\]
Set $s=p-q$. Note that $s^2=1$, $sd=ds$ and $su=-us$.
Since $p=(1+s)/2$, we readily obtain
\[
    [us,sd]=ud+du,\qquad [us,p]=u.
\]

As $sd$ commutes with $p$, taking $y=sd$ and $n=us$
in \eqref{eq:conjugation-bilinear} gives
\[
    B(du+ud,p)+B(sd,u)=0.
\]
On the other hand, since
\[
    d^2+u^2=px^2p+qx^2q
\]
commutes with $p$, it follows from
\eqref{eq:commuting-idempotent} that
\[
    B(x^2,p)=B(du+ud,p).
\]
Moreover, since $pd\in pAp$ and $qd\in qAq$, we have
\[
    B(sd,d)=B(pd-qd,pd+qd)=2B(pd,qd)=0.
\]
Using the identity $sd=pxp-qxq=xp+px-x$ and the fact that $B$
is alternating, we obtain
\[
    B(xp+px,x)=B(sd,x)=B(sd,u).
\]
Combining these equalities yields
\[
    B(x^2,p)+B(xp+px,x)=0.
\]
Since this identity is linear in $p$ and $A$ is linearly
spanned by its idempotents, we conclude that
\[
    B(x^2,y)+B(xy+yx,x)=0
    \qquad(x,y\in A).
\]
Taking $y=x$ gives $3B(x^2,x)=0$, whence $B(x^2,x)=0$.
The desired identity now follows from the definition of $B$.
\end{proof}

We now use the identity \eqref{eq:trace} to determine the form of the map.
The next proposition only requires the commutation identity
in addition to unitality and linear bijectivity.

\begin{proposition}\label{prop:standard}
Let $A=\mathcal{C}_0(H)$ or $A=\mathcal{C}(H)$.
Suppose that $\Phi:A\to A$
is a unital linear bijection satisfying
\[
    [\Phi(a^2),\Phi(a)]=0\qquad(a\in A).
\]
Then there exist a nonzero scalar $\lambda$,
an automorphism or antiautomorphism $J$ of $A$,
and a linear functional $h:A\to\mathbb{C}$ such that
\[
    \Phi(a)=\lambda J(a)+h(a)1
    \qquad(a\in A).
\]
Moreover, $h(1)=1-\lambda$.
\end{proposition}

\begin{proof}
By Proposition~\ref{prop:structure}, $Z(A)=\mathbb{C}1$ and
there exists a unital algebra isomorphism
$\theta:A\to M_3(A)$. The map
$\alpha=\theta\circ\Phi\circ\theta^{-1}$ is a unital linear
bijection of $M_3(A)$ satisfying
\[
    [\alpha(X^2),\alpha(X)]=0
    \qquad (X\in M_3(A)).
\]
Since $Z(A)$ is a field of characteristic zero, we may apply
\cite[Corollary~3.2 and Remark~3.5]{Bresar2007} with
$R=S=A$ and $n=m=3$. Thus there exist a nonzero scalar
$\lambda$, a ring homomorphism or antihomomorphism
$\beta:M_3(A)\to M_3(A)$, and an additive map
$\xi:M_3(A)\to\mathbb C$ such that
\[
    \alpha(X)=\lambda\beta(X)+\xi(X)I_3
    \qquad (X\in M_3(A)).
\]

Set $J=\theta^{-1}\circ\beta\circ\theta$ and
$h=\xi\circ\theta$. Since $\theta$ is a unital algebra
isomorphism, $J$ is a ring homomorphism or antihomomorphism
of $A$ into itself, $h:A\to\mathbb C$ is additive, and
\[
    \Phi(x)=\lambda J(x)+h(x)1
    \qquad (x\in A).
\]
The surjectivity of $\Phi$ implies that $J\ne0$.
We shall show that $J$ and $h$ are complex-linear.
Let $x\in A$ be such that $x^2=0$ and let $\mu\in\mathbb C$.
By the linearity of $\Phi$, we have
\[
    \lambda J(\mu x)
    =\mu\lambda J(x)+(\mu h(x)-h(\mu x))1.
\]
Since both $J(\mu x)$ and $J(x)$ have square zero, a nonzero
scalar term would make the right-hand side invertible,
whereas the left-hand side is nilpotent. Hence
$h(\mu x)=\mu h(x)$. Since every element of $A$ is a sum
of square-zero elements, the additivity of $h$ implies
that $h$ is complex-linear. It follows that $J$ is
complex-linear as well.

Since $\Phi(1)=1$, the element $J(1)$ is a scalar
idempotent. Moreover, $J(1)\ne0$ since $J\ne0$.
Consequently, $J(1)=1$ and $h(1)=1-\lambda$. Thus
\[
    A=\Phi(A)\subseteq J(A)+\mathbb C1=J(A),
\]
so that $J$ is surjective.
Finally, if $J(x)=0$, then
\[
    \Phi(x)=h(x)1=\Phi(h(x)1).
\]
By the injectivity of $\Phi$, we obtain $x=h(x)1$,
whence
\[
    0=J(x)=h(x)1=x.
\]
Therefore, $J$ is an automorphism or antiautomorphism
of $A$.
\end{proof}

\section{Proofs of the main results}\label{sec:mainproof}

We first establish a uniqueness result which will be
useful in the proofs of our main results.

\begin{lemma}\label{lem:uniqueness}
Let $A$ and $B$ be unital complex algebras and let
$\pi:A\to B$ be a surjective unital algebra
homomorphism. Suppose that $A$ is linearly spanned
by its square-zero elements.
If a linear mapping $\Phi:A\to B$ admits a
representation of the form
\[
    \Phi(a)=\lambda J(\pi(a))+f(a)1
    \qquad(a\in A),
\]
where $\lambda$ is a nonzero scalar, $J$ is an
automorphism or antiautomorphism of $B$, and $f$
is a linear functional on $A$, then $\lambda$, $J$
and $f$ are uniquely determined by $\Phi$.
\end{lemma}

\begin{proof}
Suppose that
\[
    \lambda_1J_1(\pi(a))+f_1(a)1
    =\lambda_2J_2(\pi(a))+f_2(a)1
    \qquad(a\in A).
\]
Let $x\in A$ be such that $x^2=0$. Then
\[
    \lambda_1J_1(\pi(x))
    =\lambda_2J_2(\pi(x))+(f_2(x)-f_1(x))1.
\]
Since both $J_1(\pi(x))$ and $J_2(\pi(x))$ are
square-zero elements, we necessarily have
$f_1(x)=f_2(x)$. Since $A$ is linearly spanned by its square-zero
elements, it follows that $f_1=f_2$. Taking $a=1$,
we obtain $\lambda_1=\lambda_2$. Finally, the
surjectivity of $\pi$ yields $J_1=J_2$.
\end{proof}

We prove Theorem~\ref{thm:quotient}, which will
be used in the proof of Theorem~\ref{thm:bh}.

\begin{proof}[Proof of Theorem~\ref{thm:quotient}]
Suppose that $\Phi$ preserves algebraic elements in both
directions. By Remark~\ref{rem:finite}(iii)--(iv) and
Lemma~\ref{lem:preimage}, $\Phi$ is bijective and
$\Phi(1)=\alpha1$ for some $\alpha\ne0$. Applying
Propositions~\ref{prop:commidentity} and~\ref{prop:standard} to
the unital linear bijection $\alpha^{-1}\Phi$ and multiplying
the resulting formula by $\alpha$ gives \eqref{eq:standard}
with $\lambda+h(1)=\alpha\ne0$.

Conversely, any map of the form \eqref{eq:standard} preserves
algebraicity in both directions since $J$, multiplication by a
nonzero scalar and scalar translations have this property.
Such a map induces the same bijection on $A/\mathbb C1$ as
$\lambda J$ and acts on $\mathbb C1$ by multiplication by
$\lambda+h(1)$. Thus it is surjective if and only if
$\lambda+h(1)\ne0$, in which case it is also injective.

Finally, suppose that $A=\mathcal{C}(H)$.
Since $A$ is a semisimple Banach algebra, $J$ is
automatically continuous by the automatic continuity
theorem for algebra isomorphisms (see \cite{Dales}),
applied to the opposite algebra in the case of an
antiautomorphism. Since $J$ and $J^{-1}$
are continuous, the linear bijection induced by
$\Phi$ on $A/\mathbb{C}1$ is continuous.

The uniqueness of the representation follows from
Lemma~\ref{lem:uniqueness} applied to the identity
mapping on $A$.
\end{proof}

\begin{proof}[Proof of Theorem~\ref{thm:bh}]
Suppose that $\Phi:\mathcal{B}(H)\to\mathcal{B}(H)$
is a surjective linear map preserving algebraic operators
in both directions.

Let $q:\mathcal{C}_0(H)\to\mathcal{C}_0(H)/\mathbb{C}1$
be the canonical quotient map and set $Q=q\circ\pi_F$.
By Remark~\ref{rem:finite}(ii), we have
\[
    \ker Q=\mathcal{F}(H)+\mathbb{C}I_H
    =\mathcal{P}(\mathcal{B}(H)).
\]
Thus $\ker Q=\mathcal P$. Applying Lemma~\ref{lem:preimage}
to $\Phi$ gives both
\[
   \Phi(\mathcal P)=\mathcal P
   \qquad\text{and}\qquad
   \Phi^{-1}(\mathcal P)=\mathcal P.
\]
The first equality proves the first assertion of (ii). The second
ensures that the map induced by $\Phi$ on the quotient by $\ker Q$
is injective. Since $\Phi$ is surjective, it
induces a linear bijection $\overline{\Phi}$ on the vector
space $\mathcal C_0(H)/\mathbb C1$ satisfying
\[
    \overline{\Phi}\circ Q=Q\circ\Phi.
\]
 If $Q(S)=Q(T)$, then $S-T\in\ker Q$, so $\Phi(S)-\Phi(T)\in\ker Q$. The reverse inclusion for preimages gives injectivity of $\overline\Phi$. By contrast, $\Phi(\F)\subseteq\F$ can fail, as Remark~\ref{rem:realization} shows. We now lift $\overline{\Phi}$ to a unital linear
bijection on $\mathcal{C}_0(H)$. To this end, choose
an algebraic complement $M$ of $\mathbb{C}1$ in
$\mathcal{C}_0(H)$. Since the restriction
\[
    q_M:=q|_M:M\to\mathcal{C}_0(H)/\mathbb{C}1
\]
is a linear bijection, the map
$\Psi:\mathcal{C}_0(H)\to\mathcal{C}_0(H)$ defined by
\[
    \Psi(x+\mu1)
    =q_M^{-1}\bigl(\overline{\Phi}(q_M(x))\bigr)
    +\mu1
    \qquad(x\in M,\ \mu\in\mathbb{C})
\]
is a unital linear bijection satisfying
$q\circ\Psi=\overline{\Phi}\circ q$.
Consequently,
\[
    q\circ\Psi\circ\pi_F
    =\overline{\Phi}\circ Q
    =Q\circ\Phi
    =q\circ\pi_F\circ\Phi.
\]
Since $\ker q=\mathbb{C}1$, we obtain
\begin{equation}\label{eq:scalar-difference}
    \pi_F(\Phi(T))-\Psi(\pi_F(T))
    \in\mathbb{C}1
    \qquad(T\in\mathcal{B}(H)).
\end{equation}
Since scalar translations preserve algebraicity,
it follows from \eqref{eq:scalar-difference}
and Remark~\ref{rem:finite}(i) that, for every
$T\in\mathcal{B}(H)$,
\[
\begin{aligned}
    \Psi(\pi_F(T))\in\mathcal{A}(\mathcal{C}_0(H))
    &\iff
    \pi_F(\Phi(T))\in\mathcal{A}(\mathcal{C}_0(H))\\
    &\iff
    \Phi(T)\in\mathcal{A}(\mathcal{B}(H))\\
    &\iff
    T\in\mathcal{A}(\mathcal{B}(H))\\
   & \iff
    \pi_F(T)\in\mathcal{A}(\mathcal{C}_0(H)).
\end{aligned}
\]
Thus, by the surjectivity of $\pi_F$, the map
$\Psi$ preserves algebraic elements in both directions.
By Theorem~\ref{thm:quotient}, there exist a nonzero
scalar $\lambda$, an automorphism or antiautomorphism
$J$ of $\mathcal{C}_0(H)$, and a linear functional
$h:\mathcal{C}_0(H)\to\mathbb{C}$ such that
\[
    \Psi(a)=\lambda J(a)+h(a)1
    \qquad(a\in\mathcal{C}_0(H)).
\]
Combining this identity with
\eqref{eq:scalar-difference}, we obtain
\[
    \pi_F(\Phi(T))-\lambda J(\pi_F(T))
    \in\mathbb{C}1
    \qquad(T\in\mathcal{B}(H)).
\]
By linearity, there exists a linear functional
$f:\mathcal{B}(H)\to\mathbb{C}$ such that
\[
    \pi_F(\Phi(T))
    =\lambda J(\pi_F(T))+f(T)1
    \qquad(T\in\mathcal{B}(H)).
\]
This proves (ii).

Conversely, suppose that (ii) is satisfied. We first record what follows
from \eqref{eq:main} alone. Both $J$ and $J^{-1}$ preserve the
scalar line, and $\lambda\ne0$. Hence, for every $T\in\B$,
\[
\begin{aligned}
 \Phi(T)\in\mathcal P
 &\iff \pi_F(\Phi(T))\in\C1\\
 &\iff J(\pi_F(T))\in\C1\\
 &\iff \pi_F(T)\in\C1\\
& \iff T\in\mathcal P.
\end{aligned}
\]
Thus $\Phi^{-1}(\mathcal P)=\mathcal P$. In particular, if
$\Phi(T)=0$, then $\pi_F(T)=-\lambda^{-1}f(T)1$ and $T\in\mathcal P$.

For each $T$, scaling by $\lambda$ and translating by $f(T)1$
preserve algebraicity in both directions. The same is true of $J$,
since reversing products leaves powers of a single element unchanged.
By Remark~\ref{rem:finite}(i), we therefore obtain
\[
\begin{aligned}
    \Phi(T)\in\mathcal{A}(\mathcal{B}(H))
    &\iff
    \pi_F(\Phi(T))\in\mathcal{A}(\mathcal{C}_0(H))\\
    &\iff
    \pi_F(T)\in\mathcal{A}(\mathcal{C}_0(H))\\
    &\iff
    T\in\mathcal{A}(\mathcal{B}(H)).
\end{aligned}
\]
It remains to prove surjectivity. Let $S\in\B$. Since $\pi_F$
and $J$ are onto, we may choose $T\in\B$ such that
\[
    \lambda J(\pi_F(T))=\pi_F(S).
\]
Equation~\eqref{eq:main} now gives
\[
    \pi_F(S-\Phi(T))=-f(T)1,
\]
so $S-\Phi(T)\in\mathcal P$. By $\Phi(\mathcal P)=\mathcal P$,
there exists $R\in\mathcal P$ with $\Phi(R)=S-\Phi(T)$.
Consequently $\Phi(T+R)=S$. This proves (i).

The uniqueness assertion follows from
Lemma~\ref{lem:uniqueness} applied to
$\pi_F:\mathcal{B}(H)\to\mathcal{C}_0(H)$.
This completes the proof.
\end{proof}

The preceding argument gives a criterion for both surjectivity
and injectivity that applies to every linear map satisfying
\eqref{eq:main}, even before either property is assumed.

\medskip
\begin{remark}
Suppose that $\Phi:\B\to\B$ is linear and satisfies \eqref{eq:main}
with $\lambda,J,f$ as in Theorem~\ref{thm:bh}. Set
$\mathcal P=\F+\C I_H$. Then
\[
 \Phi^{-1}(\mathcal P)=\mathcal P,\qquad
 \ker\Phi=\ker(\Phi|_{\mathcal P})\subseteq\mathcal P.
\]
Moreover,
\[
\begin{aligned}
 \Phi\ \text{is surjective}
 &\iff \Phi(\mathcal P)=\mathcal P,\\
 \Phi\ \text{is injective}
 &\iff \Phi|_{\mathcal P}\ \text{is injective}.
\end{aligned}
\]
Indeed, the preimage equality was established above using only
\eqref{eq:main}. It gives the kernel equality and hence the
injectivity criterion. If $\Phi$ is onto, applying $\Phi$ to the
preimage equality yields $\Phi(\mathcal P)=\mathcal P$. Conversely,
the construction of $T+R$ in the preceding proof shows that this
equality suffices.
\end{remark}

We are now in a position to prove Corollary \ref{cor:calkin}. 

\begin{proof}[Proof of Corollary~\ref{cor:calkin}]
Since the ideal of inessential operators on a Hilbert
space coincides with the ideal of compact operators
(see \cite[C.15.9, p.~229]{Muller}), it follows
from \cite[Theorem~3.2(iii)]{Smyth1982} that
\begin{equation}\label{eq:radical}
    \operatorname{rad}(\mathcal{C}_0(H))
    =\mathcal{K}(H)/\mathcal{F}(H).
\end{equation}

Let $\lambda$, $J$ and $f$ be as in
Theorem~\ref{thm:bh}. Since automorphisms and
antiautomorphisms preserve the Jacobson radical,
it follows from \eqref{eq:radical} that $J$ induces
an automorphism or antiautomorphism $J_0$ of
$\mathcal{C}(H)$ satisfying
\[
    J_0(\pi_K(T))
    =\rho(J(\pi_F(T)))
    \qquad(T\in\mathcal{B}(H)),
\]
where $\rho:\mathcal{C}_0(H)\to\mathcal{C}(H)$
is the canonical homomorphism determined by
$\rho\circ\pi_F=\pi_K$. As in the proof of Theorem~\ref{thm:quotient},
$J_0$ and $J_0^{-1}$ are automatically continuous.
Applying $\rho$ to \eqref{eq:main}, we obtain
\[
    \pi_K(\Phi(T))
    =\lambda J_0(\pi_K(T))+f(T)1
    \qquad(T\in\mathcal{B}(H)).
\]
Since $J_0(\mathbb{C}1)=\mathbb{C}1$ and
$\lambda\ne0$, it follows that
\[
    \Phi(T)\in\mathcal{K}(H)+\mathbb{C}I_H
    \iff
    T\in\mathcal{K}(H)+\mathbb{C}I_H.
\]
The surjectivity of $\Phi$ therefore yields
\[
    \Phi(\mathcal{K}(H)+\mathbb{C}I_H)
    =\mathcal{K}(H)+\mathbb{C}I_H.
\]
Moreover, under the canonical isometric
identification
\[
    \mathcal{B}(H)/
    (\mathcal{K}(H)+\mathbb{C}I_H)
    \simeq\mathcal{C}(H)/\mathbb{C}1,
\]
the linear bijection induced by $\Phi$ coincides
with that induced by $\lambda J_0$.
Consequently, it is continuous.
\end{proof}

\section{Examples and further remarks}
\label{sec:remarks}

We have already seen in the introduction that a surjective
linear map preserving algebraic operators in both directions
need not be injective. We begin this section by describing
all possible kernels of such maps.

\begin{proposition}\label{prop:kernels}
Let $\mathcal{P}=\mathcal{F}(H)+\mathbb{C}I_H$ and let
$N$ be a linear subspace of $\mathcal{B}(H)$.
The following statements are equivalent:
\begin{enumerate}[(i)]
    \item There exists a surjective linear map
    $\Phi:\mathcal{B}(H)\to\mathcal{B}(H)$ preserving
    algebraic operators in both directions such that
    $\ker\Phi=N$.

    \item $N\subseteq\mathcal{P}$ and
    $\dim(\mathcal{P}/N)=\dim\mathcal{P}$.
\end{enumerate}
Moreover, $\Phi$ can be chosen to be unital if and
only if $I_H\notin N$.
\end{proposition}

\begin{proof}
$(i)\Rightarrow(ii)$.
By Lemma~\ref{lem:preimage} and
Remark~\ref{rem:finite}(ii), we have
\[
    \ker\Phi\subseteq\mathcal{P}
    \quad\text{and}\quad
    \Phi(\mathcal{P})=\mathcal{P}.
\]
Hence $\mathcal{P}/N$ is linearly isomorphic to
$\mathcal{P}$, as desired.

$(ii)\Rightarrow(i)$.
Choose an algebraic complement $M$ of $\mathcal{P}$
in $\mathcal{B}(H)$. By assumption, there exists
a surjective linear map $L:\mathcal{P}\to\mathcal{P}$
with $\ker L=N$.
Define $\Phi:\mathcal{B}(H)\to\mathcal{B}(H)$ by
\[
    \Phi(S+T)=L(S)+T
    \qquad(S\in\mathcal{P},\ T\in M).
\]
Clearly, $\Phi$ is surjective and $\ker\Phi=N$.
Moreover,
\[
    \Phi(T)-T\in\mathcal{P}
    \qquad(T\in\mathcal{B}(H)).
\]
It follows from Remark~\ref{rem:finite}(ii) that
$\Phi$ preserves algebraic operators in both directions.

Finally, if $I_H\notin N$, we may choose a linear
isomorphism from $\mathcal{P}/N$ onto $\mathcal{P}$
sending $I_H+N$ to $I_H$. Thus, $L$ can be chosen
so that $L(I_H)=I_H$, in which case $\Phi$ is unital.
The converse is clear.
\end{proof}

In particular, every finite-dimensional subspace of
$\mathcal{F}(H)+\mathbb{C}I_H$ occurs as the kernel
of a surjective linear map preserving algebraic
operators in both directions.

The following example shows that the representation
\eqref{eq:main} in Theorem~\ref{thm:bh} cannot be
replaced by \eqref{eq:calkin}, even for bounded
unital linear bijections.

\begin{example}\label{rem:converse}
Let $H=\ell^2(\mathbb{N})$ and let $(e_n)_{n\geq1}$
be its canonical orthonormal basis. Consider the compact
operator $D$ defined by
\[
    De_1=De_2=0
    \quad\text{and}\quad
    De_n=\frac{1}{n}e_n
    \qquad(n\geq3).
\]
Let $g$ be the bounded linear functional on
$\mathcal{B}(H)$ defined by
\[
    g(T)=\langle Te_1,e_1\rangle
    -\langle Te_2,e_2\rangle,
\]
and define $\Phi:\mathcal{B}(H)\to\mathcal{B}(H)$ by
\[
    \Phi(T)=T+g(T)D
    \qquad(T\in\mathcal{B}(H)).
\]
Since $g(I_H)=g(D)=0$, $\Phi$ is a bounded unital
linear bijection with inverse given by
\[
    \Phi^{-1}(T)=T-g(T)D
    \qquad(T\in\mathcal{B}(H)).
\]
Clearly, $\Phi$ also preserves adjoints.
Moreover, since $D$ is compact,
\[
    \pi_K(\Phi(T))=\pi_K(T)
    \qquad(T\in\mathcal{B}(H)).
\]
Thus, $\Phi$ satisfies \eqref{eq:calkin} with
$\lambda=1$, $J_0=\operatorname{id}$ and $f=0$.

However, if $P$ denotes the orthogonal projection
onto $\mathbb{C}e_1$, then
\[
    \Phi(P)=P+D,
\]
which is not algebraic since it has infinitely many
distinct eigenvalues.
\end{example}

The following example shows that the automorphism or
antiautomorphism $J$ in Theorem~\ref{thm:bh} need not
be induced by an automorphism or antiautomorphism of
$\mathcal{B}(H)$, even when $\Phi$ is bounded, unital
and bijective. In fact, the obstruction persists
modulo compact operators.

\begin{example}\label{rem:shift}
Let $H=\ell^2(\mathbb{N})$ and let $V$ be the unilateral
shift on $H$. For $k=1,2$, set
\[
    P_k=I_H-V^k(V^*)^k
    \quad\text{and}\quad
    E_k=\{T\in\mathcal{B}(H):(V^*)^kTV^k=0\}.
\]
Clearly,
\[
    \mathcal{B}(H)=V^k\mathcal{B}(H)(V^*)^k\oplus E_k
\]
is a topological direct sum.

For every $T\in E_k$, we have
$(I_H-P_k)T(I_H-P_k)=0$, whence
\[
    T=P_kT+(I_H-P_k)TP_k.
\]
Thus, $\operatorname{rank}(T)\leq 2k$ and consequently
\[
    \|T\|\leq\|T\|_2\leq\sqrt{2k}\|T\|,
\]
where $\|\cdot\|_2$ denotes the Hilbert--Schmidt norm.
Thus, endowed with this norm, $E_1$ and $E_2$ are
separable infinite-dimensional Hilbert spaces.

Choose a bounded linear isomorphism $L:E_1\to E_2$
such that $L(P_1)=P_2$. Define $\Phi:\mathcal{B}(H)\to\mathcal{B}(H)$ by
\[
    \Phi(VTV^*+R)=V^2TV^{*2}+L(R)
    \qquad(T\in\mathcal{B}(H),\ R\in E_1).
\]
Clearly, $\Phi$ is a bounded unital linear bijection.
Moreover, since $E_1,E_2\subseteq\mathcal{F}(H)$,
\[
    \Phi(T)-VTV^*\in\mathcal{F}(H)
    \qquad(T\in\mathcal{B}(H)).
\]
As $\pi_F(V)$ is invertible with inverse $\pi_F(V^*)$,
we obtain
\[
    \pi_F(\Phi(T))
    =\pi_F(V)\pi_F(T)\pi_F(V)^{-1}
    \qquad(T\in\mathcal{B}(H)).
\]
Hence, by Theorem~\ref{thm:bh}, $\Phi$ preserves
algebraic operators in both directions.

Suppose that there exist a nonzero scalar $\lambda$,
an automorphism or antiautomorphism $\Psi$ of
$\mathcal{B}(H)$ and a linear functional $f$ such that
\[
    \Phi(T)-\lambda\Psi(T)-f(T)I_H
    \in\mathcal{K}(H)
    \qquad(T\in\mathcal{B}(H)).
\]
By Chernoff's theorem \cite{Chernoff}, every
automorphism of $\mathcal{B}(H)$ is inner.
Since the composition of an antiautomorphism with
the transpose is an automorphism, it follows in
either case that
$\Psi(\mathcal{K}(H))=\mathcal{K}(H)$.
Thus, $\Psi$ induces an automorphism or antiautomorphism
$\Psi_0$ of $\mathcal{C}(H)$. Setting $v=\pi_K(V)$, we have
\[
    v\pi_K(T)v^{-1}
    =\lambda\Psi_0(\pi_K(T))+f(T)1
    \qquad(T\in\mathcal{B}(H)).
\]
By Lemma~\ref{lem:uniqueness}, we obtain
$\lambda=1$, $f=0$ and
\[
    \Psi_0(x)=vxv^{-1}
    \qquad(x\in\mathcal{C}(H)).
\]
Since $\mathcal{C}(H)$ is noncommutative,
$\Psi$ is necessarily an automorphism.

Hence, there exists an invertible operator
$A\in\mathcal{B}(H)$ such that
\[
    \Psi(T)=ATA^{-1}
    \qquad(T\in\mathcal{B}(H)).
\]
Writing $a=\pi_K(A)$, we obtain 
$axa^{-1}=vxv^{-1}$ for every $x\in\mathcal{C}(H)$. 
It follows that $a^{-1}v$ belongs to the centre of $\mathcal{C}(H)$, and hence $a^{-1}v\in\mathbb{C}1$ by Proposition~\ref{prop:structure}.
Thus, $V-\mu A$ is compact for some nonzero scalar
$\mu$. The invariance of the Fredholm index under
compact perturbations now gives
\[
    -1=\operatorname{ind}(V)
    =\operatorname{ind}(\mu A)=0,
\]
a contradiction.

\end{example}

The following example shows that Theorem~\ref{thm:bh}
does not extend to arbitrary infinite-dimensional
complex Banach spaces, even for bounded unital linear
bijections fixing every algebraic operator.

\begin{example}\label{rem:banach}
By a result of Motakis \cite[Theorem~A(b)]{Motakis},
there exists a separable infinite-dimensional complex
Banach space $X$ such that $\mathcal{B}(X)/\mathcal{K}(X)$
is isomorphic, as a Banach algebra, to $C([-1,1])$.
Hence, there exists a continuous surjective algebra
homomorphism
\[
    \rho:\mathcal{B}(X)\longrightarrow C([-1,1])
\]
with $\ker\rho=\mathcal{K}(X)$. Let $u\in C([-1,1])$ be defined by $u(t)=t$ and
choose $S\in\mathcal{B}(X)$ such that $\rho(S)=u$.
Consider the bounded linear functional $f$ on
$\mathcal{B}(X)$ defined by
\[
    f(T)=\frac{\rho(T)(1)-\rho(T)(-1)}{2}
    \qquad(T\in\mathcal{B}(X)).
\]
Clearly,
\[
    f(I_X)=0,\qquad f(S)=1,\qquad f(S^2)=0.
\]
Define $\Phi:\mathcal{B}(X)\to\mathcal{B}(X)$ by
\[
    \Phi(T)=T+f(T)S^2
    \qquad(T\in\mathcal{B}(X)).
\]
Then $\Phi$ is a bounded unital
linear bijection with inverse given by
\[
    \Phi^{-1}(T)=T-f(T)S^2
    \qquad(T\in\mathcal{B}(X)).
\]

If $T$ is algebraic, then so is $\rho(T)$.
Hence, $\rho(T)$ takes only finitely many values
and is therefore constant by the connectedness
of $[-1,1]$.
Thus, $f(T)=0$ and $\Phi(T)=T$.
Since $\Phi$ is injective and fixes every algebraic
operator, it preserves algebraic operators in both
directions.

Let $\mathcal{I}=\mathcal{F}(X)$ or $\mathcal{K}(X)$
and denote by $\pi$ the canonical homomorphism onto
$\mathcal{B}(X)/\mathcal{I}$.
Suppose that there exist a nonzero scalar $\lambda$,
a Jordan automorphism $J$ of $\mathcal{B}(X)/\mathcal{I}$
and a linear functional $h$ on $\mathcal{B}(X)$ such that
\[
    \pi(\Phi(T))=\lambda J(\pi(T))+h(T)1
    \qquad(T\in\mathcal{B}(X)).
\]
Since $J$ preserves squares, we have
\[
    (\Phi(T)-h(T)I_X)^2
    -\lambda(\Phi(T^2)-h(T^2)I_X)
    \in\mathcal{I}.
\]
Taking $T=S$ and recalling that
$\Phi(S)=S+S^2$ and $\Phi(S^2)=S^2$, we obtain
\[
    (S+S^2-h(S)I_X)^2
    -\lambda(S^2-h(S^2)I_X)
    \in\mathcal{I}.
\]
Since $\mathcal{I}\subseteq\ker\rho$, applying $\rho$
yields
\[
    (u+u^2-h(S)1)^2
    =\lambda(u^2-h(S^2)1),
\]
which is impossible since the two sides are
polynomials in $u$ of different degrees.
\end{example}

We conclude by showing that every automorphism or
antiautomorphism of $\mathcal{C}_0(H)$ occurs in
the representation \eqref{eq:main}, even if $\Phi$
is required to be unital and bijective.

\begin{remark}\label{rem:realization}
Let $J$ be an arbitrary automorphism or antiautomorphism
of $\mathcal{C}_0(H)$. Choose a linear mapping
\[
    s:\mathcal{C}_0(H)\longrightarrow\mathcal{B}(H)
\]
such that
\[
    \pi_F\circ s=\operatorname{id}_{\mathcal{C}_0(H)}
    \qquad\text{and}\qquad s(1)=I_H.
\]
Such a mapping can be obtained by choosing an algebraic
complement of $\mathcal{F}(H)$ in $\mathcal{B}(H)$
containing $I_H$.
Since
\[
    \mathcal{B}(H)
    =\mathcal{F}(H)\oplus s(\mathcal{C}_0(H)),
\]
for every linear functional $g$ on $\mathcal{F}(H)$,
we may define a linear mapping
$\Phi:\mathcal{B}(H)\to\mathcal{B}(H)$ by
\[
    \Phi(F+s(a))=F+s(J(a))+g(F)I_H,
\]
where $F\in\mathcal{F}(H)$ and $a\in\mathcal{C}_0(H)$.
Clearly, $\Phi$ is unital and bijective, with inverse
given by
\[
    \Phi^{-1}(F+s(a))
    =F+s(J^{-1}(a))-g(F)I_H.
\]
Define a linear functional $f$ on $\mathcal{B}(H)$ by
\[
    f(F+s(a))=g(F)
    \qquad(F\in\mathcal{F}(H),\
    a\in\mathcal{C}_0(H)).
\]
Since $\pi_F\circ s=\operatorname{id}_{\mathcal{C}_0(H)}$,
we have
\[
    \pi_F(\Phi(T))=J(\pi_F(T))+f(T)1
    \qquad(T\in\mathcal{B}(H)).
\]
Hence, by Theorem~\ref{thm:bh}, $\Phi$ preserves
algebraic operators in both directions.

For a concrete example, let $(E_{ij})_{i,j\geq1}$
be matrix units associated with an orthonormal
sequence in $H$ and set
\[
    g(F)=\operatorname{tr}((I_H+E_{21})F)
    \qquad(F\in\mathcal{F}(H)).
\]
For $P_n=\sum_{k=1}^n E_{kk}$, we have
\[
    \Phi(P_n)=P_n+nI_H
    \quad\text{and}\quad
    \Phi(E_{12})=E_{12}+I_H.
\]
Thus, $\Phi$ is unbounded and does not map
$\mathcal{F}(H)$ into itself.
Moreover, $\Phi(P_1)$ is not idempotent, and
$\Phi(E_{12})$ is invertible although $E_{12}^2=0$.
\end{remark}

\section*{Declaration of AI-assisted technologies}
ChatGPT (OpenAI) was used to assist with language editing, literature searches, organization of references, and the development and checking of parts of the mathematical arguments and exposition. The authors take responsibility for the final content of the manuscript.

\end{document}